\documentclass[11pt,reqno]{amsart}
\usepackage[T1]{fontenc}
\usepackage{lmodern,amsmath,amssymb,mathtools,esint}
\usepackage[letterpaper,textwidth=6.2in,textheight=8.79in,centering]{geometry}
\usepackage{microtype}
\usepackage[bookmarksnumbered,hidelinks]{hyperref}
\hypersetup{pdftitle={Gradient continuity and Holder estimates for degenerate orthotropic equations},
 pdfauthor={Tianyu Guan, Lihe Wang, Chunqin Zhou},
 pdfsubject={Gradient estimates for scalar degenerate elliptic equations}}
\newtheorem{thm}{Theorem}[section]
\newtheorem{lm}[thm]{Lemma}

\newtheorem{cor}[thm]{Corollary}
\theoremstyle{definition}
\newtheorem{definition}[thm]{Definition}
\newtheorem{rem}[thm]{Remark}
\numberwithin{equation}{section}
\DeclareMathOperator*{\esssup}{ess\,sup}
\DeclareMathOperator*{\essinf}{ess\,inf}
\DeclareMathOperator*{\osc}{osc}
\DeclareMathOperator{\sgn}{sgn}
\newcommand{\W}{W^{1,2}_{\rm loc}}
\newcommand{\Lip}{\operatorname{Lip}}
\newcommand{\R}{\mathbb R}
\allowdisplaybreaks[2]
\begin{document}
\pagestyle{plain}
\title[Gradient regularity for degenerate orthotropic equations]{Gradient continuity and H\"older estimates for
degenerate orthotropic equations}
\author{Tianyu Guan\\
 \small{School of Mathematical Sciences, Shanghai Jiao Tong University}\\
 \small{Shanghai, China}\\\\
 \small{Jingqi Liang}\\
 \small{School of Mathematics, Hohai University, Nanjing, China}\\\\
\small{Lihe Wang}\\
 \small{Department of Mathematics, University of Iowa, Iowa City, IA, USA}\\\\
\small{Chunqin Zhou}\\
 \small{School of Mathematical Sciences, Shanghai Jiao Tong University}\\
 \small{Shanghai, China}}
\date{}

\begin{abstract}
Let $\Omega\subset\R^n$ be open, $n\geq3$. We prove that locally
Lipschitz weak solutions of
$$\sum_{i=1}^n\partial_i G_i(\partial_i u)=0
$$ 
are continuously
differentiable if $G_i\in C^1(\R)$ and $G_i'(t)>0$ for $t\ne0$.
If $G_i'(t)$ is comparable to $|t|^{p_i-2}$ with $2\leq p_i<\infty$,
we obtain an interior $C^{1,\alpha}$ estimate without any restriction
on the ratio of the largest to the smallest exponent. In particular,
every weak solution $u\in W^{1,p}_{\rm loc}(\Omega)$ of the
orthotropic $p$-Laplace equation is locally $C^{1,\alpha}$ for
$2\leq p<\infty$. For $G_i(t)=|t|^{p_i-2}t$ with unequal exponents,
the same conclusion holds for locally bounded weak solutions with
$\partial_i u\in L^{p_i}_{\rm loc}(\Omega)$ for every $i$.
The proof of continuity combines an energy estimate for truncated
directional derivatives with a supporting plane argument for
$F(z)=|z|^2+\sum_i|z_i|$. The terms $|z_i|$ control the gradient
components in the degenerate directions. For the H\"older estimate
we determine at each scale which directions may still degenerate
and reduce the oscillation bounds for all partial derivatives on
the same smaller rectangle.
\end{abstract}
\maketitle

\section{Introduction}

Let $\Omega\subset\R^n$ be open, $n\geq3$. In this paper we study the interior regularity for locally Lipschitz weak solutions of
\begin{equation}\label{general}
 \sum_{i=1}^n\partial_i G_i(\partial_i u)=0\qquad\text{in }\Omega,
\end{equation}
where
\begin{equation}\label{structure}
 G_i\in C^1(\R),\qquad G_i'(t)>0\quad\text{for }t\ne0,
 \qquad 1\leq i\leq n.
\end{equation}
The derivatives $G_i'$ may vanish at zero at different rates,
even to infinite order.

For $G_i(t)=|t|^{p-2}t$, $2\leq p<\infty$, we obtain the
orthotropic $p$-Laplace equation
\begin{equation}\label{problem}
 \sum_{i=1}^n\partial_i\bigl(|\partial_i u|^{p-2}\partial_i u\bigr)=0
 \qquad\text{in }\Omega.
\end{equation}
For $p>2$, the quadratic form associated with the linearization
at $Du=z$ is $(p-1)\sum_i|z_i|^{p-2}\xi_i^2$. Thus, even where
$|Du|$ is bounded away from zero, the equation may degenerate
in as many as $n-1$ coordinate directions.

In the plane, Bousquet and Brasco~\cite[Main Theorem]{BB} proved
that solutions of \eqref{problem} are of class $C^1$ for all
$1<p<\infty$. For $p>2$ their proof uses the scale invariance of
the Dirichlet integral of $w_i=|\partial_i u|^{(p-2)/2}\partial_i u$.
In dimension $n\geq3$, the local square integrability of $Dw_i$
alone does not imply that $r^{2-n}\int_{B_r(x)}|Dw_i|^2$ tends
to zero at every point $x$.

In arbitrary dimensions, Bousquet, Brasco, Leone and
Verde~\cite[Theorem~1.1]{BBLV} proved a local Lipschitz estimate
for \eqref{problem} when $p\geq2$. Bousquet, Brasco and
Leone~\cite[Remark~1.2]{BBL} discussed the question of gradient
continuity in higher dimensions. More generally, Mooney~\cite[Section~7,
item~3]{Mooney} asked whether Lipschitz minimizers of the integral
with density $\sum_i|z_i|^{p_i}$, $1<p_i<\infty$, are of class
$C^1$ in higher dimensions. Our main result gives a common
modulus of continuity for gradients with a prescribed bound.

\begin{thm}[Interior $C^1$ regularity]\label{continuous}
Assume \eqref{structure}. If $u\in W^{1,\infty}_{\rm loc}(\Omega)$
is a weak solution of \eqref{general}, then $u\in C^1(\Omega)$.
Moreover, let $B_R\Subset\Omega$ and suppose that
$\|Du\|_{L^\infty(B_R)}\leq M$ for some $M>0$. There is a modulus of
continuity $\omega$, depending only on $n$, $M$ and the restrictions
of the $G_i'$ to $[-M,M]$, such that
\begin{equation}\label{gradient-modulus}
 |Du(x)-Du(y)|\leq M\,\omega\left(\frac{|x-y|}{R}\right)
 \qquad(x,y\in B_{R/2}).
\end{equation}
\end{thm}

Taking $G_i(t)=p_i|t|^{p_i-2}t$ gives an affirmative answer to
Mooney's question when $p_i\geq2$ for all $i$. Under
\eqref{structure} alone, a bound on $u$ does not suffice to
control $Du$, as shown at the end of Section~\ref{sec:continuity}.

We outline the proof of Theorem~\ref{continuous}. Let $v$ be a
normalized solution with $|\partial_i v|\leq1$ for every $i$.
For concentric cubes $Q_r=x_0+(-r,r)^n$, set
\begin{equation}\label{height}
 F(z)=|z|^2+\sum_{i=1}^n|z_i|,\qquad
 \Phi(r)=\esssup_{Q_r}F(Dv).
\end{equation}
Our choice of $F$ is motivated in part by the geometric argument
of Colombo and Figalli~\cite[(52) and Lemma~4.1]{CF}. In a strictly
convex body, points close to a supporting hyperplane are close
to the point of contact. For the sublevel sets of $F$ we obtain
a stronger estimate for the components that vanish at the point
of contact. Indeed, for $a\in[-1,1]^n\setminus\{0\}$ and
$\zeta_i=2a_i+\sgn(a_i)$, with $\sgn(0)=0$, we have
\begin{equation}\label{support-intro}
 |z-a|^2+\sum_{a_j=0}|z_j|
 \leq F(z)-F(a)-\zeta\cdot(z-a).
\end{equation}
Suppose for simplicity that $F(Dv)\leq F(a)$ in $Q_{4r}$ and set
$T=(\zeta\cdot(Dv-a)+\delta)_+$. On $\{T>0\}$ we have
$|Dv-a|\leq\sqrt\delta$. If $a_i\ne0$, then $|\partial_i v|$
is bounded away from zero for small $\delta$. If $a_j=0$, the
term $|z_j|$ in $F$ improves the bound on $|\partial_j v|$ from
$\sqrt\delta$ to $\delta$. This bound enters quadratically in
the energy estimate for truncated directional derivatives.
Combining the estimates in the two sets of directions, we obtain
\[
 \int_{Q_{4r}}|D(\eta T^2)|^2\,dx
 \leq C\delta^2\int_{Q_{4r}}T^2|D\eta|^2\,dx
\]
for every cutoff $\eta$ in $Q_{4r}$. Dividing by $\delta^4$
gives an estimate for $T/\delta$ independent of $\delta$.

Following the iteration argument of Wang~\cite[proof of Theorem~2]{Wang},
we apply this estimate to successive truncations of $\zeta\cdot Dv$. If $Dv$ comes sufficiently close to $a$ on a set of positive
measure in $Q_r$, a level set argument then gives small oscillation
of $Dv$ in $Q_r$. Allowing a small error in the upper bound for
$F(Dv)$ and using a finite covering of $[-1,1]^n$, we show that
it suffices to have $\Phi(4r)-\Phi(r)$ small. Since
$0\leq\Phi\leq2n$, the sum of these differences over successive
scales is bounded by $2n$ in every dimension. Thus for every $\varepsilon>0$ there exists
$\rho\in(0,1)$ such that
\[
 \max_{1\leq i\leq n}\osc_{Q_{\rho r}}\partial_i v
 \leq\varepsilon\qquad\text{whenever }Q_r\Subset\Omega.
\]
The same $\rho$ works for a family of normalized solutions if
the $G_i'$ are uniformly bounded on compact intervals and
uniformly positive on compact subsets of $\R\setminus\{0\}$.

The modulus in Theorem~\ref{continuous} need not be of power type,
even for smooth $G_i$ (see also \cite[Remark~1.3]{CF}).

Indeed, take $G_i=G$ with $G(0)=0$ and
$G(t)=\sgn(t)e^{-1/t^2}$ for $t\ne0$. Then $G$ satisfies
\eqref{structure}. In $(-1/2,1/2)^n$ set
\[
 u(x)=\int_0^{x_1}G^{-1}(s)\,ds-\int_0^{x_2}G^{-1}(s)\,ds.
\]
Since $(G(\partial_i u))_{i=1}^n=(x_1,-x_2,0,\ldots,0)$, $u$ is
a Lipschitz weak solution of \eqref{general}. However,
\[
 |Du(te_1)-Du(0)|=\frac{1}{\sqrt{\log(1/t)}}\qquad(0<t<1/2).
\]

To obtain a H\"older estimate, we assume that for some
$\Lambda\geq1$ and $2\leq p_i<\infty$,
\begin{equation}\label{power}
 \Lambda^{-1}|t|^{p_i-2}\leq G_i'(t)\leq\Lambda |t|^{p_i-2}
 \qquad(t\in\R,\ 1\leq i\leq n),
\end{equation}
with the convention $|t|^0=1$.

\begin{thm}[Interior H\"older estimate]\label{main}
Assume \eqref{structure} and \eqref{power}. Let
$u\in W^{1,\infty}_{\rm loc}(\Omega)$ be a weak solution of
\eqref{general}. Then $u\in C^{1,\alpha}_{\rm loc}(\Omega)$ for some
$\alpha\in(0,1)$. For $B_R\Subset\Omega$, set
\[
 M=\|Du\|_{L^\infty(B_R)},\qquad
 \mu_*=\max_{1\leq i,j\leq n}M^{p_j/p_i}.
\]
If $M>0$, then
\begin{equation}\label{anisotropic-estimate}
 R^\alpha[Du]_{C^{0,\alpha}(B_{R/2})}
 \leq C\mu_*\left(\frac{\mu_*}{M}\right)^\alpha .
\end{equation}
Here $C$ and $\alpha$ depend only on $n,\Lambda$ and the exponents.
In particular, if $p_i=p$ for every $i$, then
\begin{equation}\label{equal-estimate}
 R^\alpha[Du]_{C^{0,\alpha}(B_{R/2})}
 \leq C\|Du\|_{L^\infty(B_R)} .
\end{equation}
\end{thm}

Wang~\cite[Sections~3 and~4]{WangScalar} distinguished the degenerate
and nondegenerate cases for $p$-harmonic functions. See also
Jin and Silvestre~\cite[Section~4]{JS}.
Here the two cases may occur at the same point in different
coordinate directions. By the uniform oscillation estimate above,
if $|\partial_i v(x_0)|$ is small, then $|\partial_i v|$ is small throughout
a fixed smaller cube. Otherwise $|\partial_i v|$ stays away from zero
there. An anisotropic rescaling preserves the coefficient bounds
in both cases, so the same $\rho$ works at every step of the
iteration.

Combining Theorem~\ref{main} with the local Lipschitz estimates in
\cite{BBgrowth} and \cite{BBLV}, we obtain the following corollaries
without any restriction on the ratio of the largest to the
smallest exponent.

\begin{cor}[Equal exponents]\label{cor-equal}
Let $2\leq p<\infty$. Every weak solution
$u\in W^{1,p}_{\rm loc}(\Omega)$ of \eqref{problem} belongs to
$C^{1,\alpha}_{\rm loc}(\Omega)$. For every $B_R\Subset\Omega$,
\begin{equation}\label{main-estimate}
 \|Du\|_{L^\infty(B_{R/2})}
   +R^\alpha[Du]_{C^{0,\alpha}(B_{R/2})}
 \leq C\left(\fint_{B_R}|Du|^p\,dx\right)^{1/p},
\end{equation}
where $C$ and $\alpha$ depend only on $n$ and $p$.
\end{cor}

\begin{cor}[Unequal exponents]\label{unequal}
Let $2\leq p_i<\infty$ for $1\leq i\leq n$. Let $u$ be a locally
bounded weak solution of
\begin{equation*}
 \sum_{i=1}^n\partial_i\bigl(|\partial_i u|^{p_i-2}\partial_i u\bigr)=0
 \qquad\text{in }\Omega
\end{equation*}
with $\partial_i u\in L^{p_i}_{\rm loc}(\Omega)$ for each $i$.
Then $u\in C^{1,\alpha}_{\rm loc}(\Omega)$. For every
$B_R\Subset\Omega$ with $M>0$, \eqref{anisotropic-estimate} holds
with $M$ and $\mu_*$ as in Theorem~\ref{main}. The constants $C$
and $\alpha$ depend only on $n$ and the exponents.
\end{cor}

The examples in Section~\ref{sec:holder} show that the exponent
in Corollary~\ref{cor-equal} cannot exceed $1/(p-1)$ and that
local boundedness in Corollary~\ref{unequal} cannot be omitted
in general (see \cite[Remark~1.1]{BB} and \cite{Giaquinta}).

In Section~\ref{sec:prelim} we recall the local Lipschitz estimates
and prove a variant of De Giorgi's lemma. The energy estimates for
truncated directional derivatives in Section~\ref{sec:energy} yield
the level set estimates in Section~\ref{sec:levels}. In
Section~\ref{sec:continuity} we prove Theorem~\ref{continuous} and
obtain a uniform oscillation estimate. We use this estimate in
Section~\ref{sec:iteration} to prove geometric decay of the
oscillations of the partial derivatives. Finally, in
Section~\ref{sec:holder} we prove Theorem~\ref{main} and its
corollaries and give a H\"older estimate for $V_i(\partial_i u)$.

\section{Preliminaries}\label{sec:prelim}
Firstly we give some notations. Let $n\ge3$, $Q_r(x)=x+(-r,r)^n$ and $B_r(x)=\{y:|y-x|<r\}$.
When the center is clear, we write $Q_r$ and $B_r$. We also use
\[
 (f)_E=\frac1{|E|}\int_E f dx,\qquad
 \osc_E f=\esssup_E f-\essinf_E f,\qquad t_+=\max(t,0).
\]
We use $e_j$ for the $j$-th coordinate vector, $D$ for the weak
gradient. A cutoff $\eta$
in an open set $\Omega$ is a compactly supported Lipschitz function in that
set with $0\leq\eta\leq1$, denoted by $\eta\in\Lip_{c}(\Omega)$.

\begin{definition}[Weak solution]
A function $u\in W^{1,1}_{\rm loc}(\Omega)$ is a weak solution of \eqref{general} in
$\Omega$ if $G_i(\partial_i u)\in L^1_{\rm loc}(\Omega)$ for every $i$ and
\[
 \sum_{i=1}^n\int_\Omega G_i(\partial_i u)\,\partial_i\varphi dx=0
 \qquad\text{for all }\varphi\in C_c^\infty(\Omega).
\]
\end{definition}

We first recall the local gradient estimate needed for 
Corollary \ref{cor-equal} and \ref{unequal}. 

\begin{lm}\label{known}
Let $2\le p_i<\infty$ and $G_i(t)=|t|^{p_i-2}t$ for $1\le i\le n$.
Suppose that $u$ is a weak solution of \eqref{general} with
$\partial_i u\in L^{p_i}_{\rm loc}(\Omega)$ for every $i$.
\begin{enumerate}
\item[(1)] If $p_1=\cdots=p_n=p$, then for every $B_{2s}(y)\Subset\Omega$,
\begin{equation}\label{local-bound}
 \|Du\|_{L^\infty(B_{s/2}(y))}
 \leq C(n,p)\left(\fint_{B_s(y)}|Du|^p\,dx\right)^{1/p}.
\end{equation}
\item[(2)] For arbitrary $p_i\ge2$, if $u\in L^\infty_{\rm loc}(\Omega)$,
then $Du\in L^\infty_{\rm loc}(\Omega)$.
\end{enumerate}
\end{lm}

\begin{proof}
Fix $U\Subset U'\Subset\Omega$ and let
\[
 \mathcal E(w;U)=\sum_{i=1}^n\frac1{p_i}\int_U|\partial_i w|^{p_i}dx.
\]
For $\varphi\in W^{1,1}_0(U)$ with $\partial_i\varphi\in L^{p_i}(U)$ for every $i$,
let $\varphi_h\in C_c^\infty(U')$ be a standard mollification of its zero
extension $\tilde\varphi$ for sufficiently small $h>0$. By H\"older's inequality,
\[
 \left|\int_{U'}G_i(\partial_i u)\,\partial_i(\varphi_h-\tilde\varphi)\right|
 \le\|\partial_i u\|_{L^{p_i}(U')}^{p_i-1}
 \|\partial_i(\varphi_h-\tilde\varphi)\|_{L^{p_i}(U')}\to0,\quad \text{as}~h\rightarrow0.
\]
The weak equation therefore gives
\[
 \sum_i\int_U G_i(\partial_i u)\,\partial_i\varphi  dx
 =\lim_{h\rightarrow0}\sum_i\int_{U'}G_i(\partial_i u)\,\partial_i\varphi_h dx=0.
\]
By the convexity of $t\mapsto |t|^{p_i}/p_i$,
\[
 \frac{|\partial_i u+\partial_i\varphi|^{p_i}-|\partial_i u|^{p_i}}{p_i}
 \ge G_i(\partial_i u)\,\partial_i\varphi .
\]
Integrating over $U$ and summing over $i$, we obtain
\[
 \mathcal E(u+\varphi;U)-\mathcal E(u;U)
 \ge\sum_i\int_U G_i(\partial_i u)\,\partial_i\varphi=0.
\]

For this local minimizer, \cite[Theorem~1.1, (1.5)]{BBLV} gives \eqref{local-bound} with zero
thresholds, zero forcing and $h=n$ in their notation for equal exponents. For unequal exponents,
 we order the coordinates so that
$p_1\leq\cdots\leq p_n$ and apply the local Lipschitz estimate of
Bousquet and Brasco~\cite[Theorem~1.1]{BBgrowth} to get the second result.
\end{proof}

Next we introduce the following form of De Giorgi's lemma.

\begin{lm}\label{small-set}
Let $f$ be measurable on $Q_R$. Suppose that for every
$0\leq t<1/2$, $(f-t)_+^2\in W^{1,2}_{\rm loc}(Q_R)$ and for every cutoff $\eta$ in $Q_R$,
\begin{equation}\label{small-energy}
 \int_{Q_R}|D(\eta(f-t)_+^2)|^2
 \leq C_0\int_{Q_R\cap\{f>t\}}|D\eta|^2.
\end{equation} 
Then there exists
$\nu=\nu(n,C_0)>0$ such that
\[
 |Q_R\cap\{f>0\}|\leq\nu |Q_R|
 \quad\Longrightarrow\quad \esssup_{Q_{R/2}} f\leq\frac12 .
\]
\end{lm}

\begin{proof}
For $m\geq0$, set
\[
 r_m=\frac{R}{2}(1+2^{-m}),\qquad t_m=\frac{1-2^{-m}}{2},
 \qquad Y_m=\frac{|Q_{r_m}\cap\{f>t_m\}|}{|Q_R|}.
\]
Choose a cutoff function $\eta_{m}$ in $Q_{r_m}$ and $\eta_{m}=1$ on $Q_{r_{m+1}}$
with $|D\eta_{m}|\leq C2^{m+2}/R$. Set $q=n/(n-2)$, then by Sobolev inequality
and \eqref{small-energy},
\[
 \begin{aligned}
 2^{-4m-8}Y_{m+1}^{1/q}=(t_{m+1}-t_m)^4Y_{m+1}^{1/q}
  &\leq\left(\frac{1}{|Q_{R}|}\int_{Q_{r_{m+1}}\cap\{f>t_{m+1}\}}|\eta_{m}(f-t_m)_+^2|^{2q}\,dx\right)^{1/q}\\
 &\leq\left(\fint_{Q_R}|\eta_{m}(f-t_m)_+^2|^{2q}\,dx\right)^{1/q}\\
 &\leq CR^2\fint_{Q_R}|D(\eta_{m}(f-t_m)_+^2)|^2\,dx\\
 &\leq \frac{CR^2}{|Q_{R}|}\int_{Q_{r_{m}}\cap\{f>t_{m}\}}|D\eta_{m}|^2\,dx
 \leq C C_0\,2^{2m+2}Y_m .
 \end{aligned}
\]
Hence we obtain
$$Y_{m+1}\leq C_1 B^mY_m^q$$
with $C_1>1$ depending only
on $n,C_0$ and $B=2^{6q}$. Now we choose 
$$\nu=C_1^{-1/(q-1)}B^{-1/(q-1)^2},$$
if $Y_0\leq\nu$, induction gives
$Y_m\leq\nu B^{-m/(q-1)}$. Letting $m\rightarrow\infty$, then we prove the lemma.
\end{proof}

Assume $G_i\in C^1(\R)$ and $G_i'(r)>0$ for $r\ne0$. Choose $L_0\ge1$ and
$\kappa:(0,5]\to(0,\infty)$ so that, for every $i$,
\[
 0\le G_i'(r)\le L_0\quad (|r|\le5),\qquad
 G_i'(r)\ge\kappa(d)\quad (0<d\le |r|\le5).
\]
One may take $\kappa(d)=\min\limits_{i,\,d\le|r|\le5}G_i'(r)$. Define
\[
 V_i(t)=\int_0^t\sqrt{G_i'(r)}\,dr,\qquad
 S_i(s,t)=\int_0^1G_i'(s+\theta(t-s))\,d\theta .
\]

For convenience, we collect here some properties of $G_i$, $V_i$ and $S_i$
that will be used in the proofs in next Sections.
\begin{lm}[Properties of $V_i$ and $G_i$]\label{lem.2.4}
Fix $1\le i\le n$.
\begin{enumerate}
\item[(1)] Both $V_i$ and $G_i$ are strictly increasing on $\R$. For $s,t\in[-5,5]$,
\begin{equation}\label{2.3}
 G_i(t)-G_i(s)=(t-s)S_i(s,t),\qquad 0\le S_i(s,t)\le L_0.    
\end{equation}

\item[(2)] For $s,t\in[-5,5]$,
\begin{equation}\label{2.4}
    |V_i(t)-V_i(s)|^2\le (G_i(t)-G_i(s))(t-s)\le L_0|t-s|^2,
\end{equation}
\begin{equation}\label{2.5}
     |G_i(t)-G_i(s)|\le\sqrt{L_0}\,|V_i(t)-V_i(s)|.
\end{equation}
\item[(3)] If $s,t\in[-5,5]$ and $\ell=|t-s|>0$, then
\begin{equation}\label{2.6}
 |V_i(t)-V_i(s)|\ge\frac{\ell}{2}\sqrt{\kappa(\ell/4)}.
\end{equation}

\item[(4)] If $s,t\in[-3,3]$ and $\max\{|s|,|t|\}\ge d>0$, then for $b_d=\displaystyle\frac d{12}\kappa(d/2)$, $c_d=\displaystyle \frac d{12}\sqrt{\kappa(d/2)}$,
\begin{equation}\label{2.7}
     S_i(s,t)\ge b_d,\quad |V_i(t)-V_i(s)|\ge c_d|t-s|.
\end{equation}

\item[(5)] $G_i\circ V_i^{-1}$ belongs to $C^1(V_i(\R))$ and
\begin{equation}\label{2.8}
 (G_i\circ V_i^{-1})'(V_i(t))=\sqrt{G_i'(t)}
 \qquad(t\in\R).
\end{equation}
In particular, if $|z|\le3$ a.e.\ in $\Omega$ and $V_i(z)\in\W(\Omega)$, then
\[
 G_i(z)\in\W(\Omega),\qquad
 D[G_i(z)]=\sqrt{G_i'(z)}\,D[V_i(z)]\quad\text{a.e.}
\]

\item[(6)] Let $z$ be as in (5) and $0<d\le3$. If $\chi:\R\to\R$ is Lipschitz
and constant on $[-d,d]$, then
\begin{equation}\label{2.9}
 \chi(z)\in\W(\Omega),\qquad
 |D[\chi(z)]|\le\frac{\Lip(\chi)}{c_d}|D[V_i(z)]|\quad\text{a.e.}
\end{equation}
\end{enumerate}
\end{lm}
\begin{proof}
(1) This follows directly from the properties of $G_i$ and $V_i$.

(2)By symmetry, assume $s<t$. Cauchy--Schwarz inequality and \eqref{2.3} give
\[
 |V_i(t)-V_i(s)|^2
 \le(t-s)\int_s^t G_i'(r)\,dr
 =(t-s)^2S_i(s,t)\le L_0(t-s)^2.
\]
Integrating $G_i'\le\sqrt{L_0}\sqrt{G_i'}$ over $[s,t]$ yields \eqref{2.5}.

(3)
Assume $s<t$, so $\ell=t-s$. Then
\[
 \big|[s,t]\cap\{|r|\ge\ell/4\}\big|
 =\ell-\big|[s,t]\cap(-\ell/4,\ell/4)\big|\ge\ell-\ell/2=\ell/2 .
\]
Hence
\[
 V_i(t)-V_i(s)=\int_s^t\sqrt{G_i'(r)}\,dr
 \ge\int_{[s,t]\cap\{|r|\ge\ell/4\}}\sqrt{\kappa(\ell/4)}\,dr
 \ge\frac{\ell}{2}\sqrt{\kappa(\ell/4)} .
\]

(4)
By symmetry, we assume $|s|\ge d$. For $0\le\theta\le d/12$, $|t-s|\le6$ gives
\[
 3\ge |s+\theta(t-s)|\ge |s|-\theta|t-s|\ge d-6\theta\ge d/2 .
\]
Thus $G_i'(s+\theta(t-s))\ge\kappa(d/2)$ throughout $\theta\in[0,d/12]$, and
\begin{align*}
 S_i(s,t)&=\int_0^1G_i'(s+\theta(t-s))\,d\theta\\
 &\ge\int_0^{d/12}G_i'(s+\theta(t-s))\,d\theta
 \ge\frac d{12}\kappa(d/2)=b_d .
\end{align*}
Similarly, 
\begin{align*}
 |V_i(t)-V_i(s)|
 &=|t-s|\int_0^1\sqrt{G_i'(s+\theta(t-s))}\,d\theta\\
 &\ge |t-s|\int_0^{d/12}\sqrt{G_i'(s+\theta(t-s))}\,d\theta\\
 &\ge |t-s|\frac d{12}\sqrt{\kappa(d/2)}=c_d|t-s|.
\end{align*}

(5)
By (1), $V_i(s)\to V_i(t)$ if and only if $s\to t$. For $s\ne t$,
\[
 \frac{(G_i\circ V_i^{-1})(V_i(s))-(G_i\circ V_i^{-1})(V_i(t))}
 {V_i(s)-V_i(t)}
 =\frac{G_i(s)-G_i(t)}{V_i(s)-V_i(t)} .
\]
For $s>t$, 
\[
 \min_{[t,s]}\sqrt{G_i'}
 \le\frac{G_i(s)-G_i(t)}{V_i(s)-V_i(t)}=\frac{\displaystyle\int_t^s\sqrt{G_i'(r)}\,\sqrt{G_i'(r)}\,dr}
 {\displaystyle\int_t^s\sqrt{G_i'(r)}\,dr}
 \le\max_{[t,s]}\sqrt{G_i'} .
\]
For $s<t$, interchange the endpoints. As $s\to t$, both bounds tend to
$\sqrt{G_i'(t)}$, even if $G_i'(t)=0$. Thus
$(G_i\circ V_i^{-1})'=\sqrt{G_i'}\circ V_i^{-1}$ is continuous.
The Sobolev chain rule gives
\[
 D[G_i(z)]=(G_i\circ V_i^{-1})'(V_i(z))D[V_i(z)]
 =\sqrt{G_i'(z)}\,D[V_i(z)] .
\]

(6)
For $s,t\in[-3,3]$,if $s,t\in[-d,d]$, then
$\chi(t)=\chi(s)$. if $d<|s|\leq 3$, then by (4),
\[
 |\chi(t)-\chi(s)|\le\Lip(\chi)|t-s|
 \le\frac{\Lip(\chi)}{c_d}|V_i(t)-V_i(s)|.
\]
Hence $\chi\circ V_i^{-1}$ is Lipschitz on $V_i([-3,3])$. \eqref{2.9} is a straight result by applying Sobolev chain rule to
$\chi(z)=(\chi\circ V_i^{-1})(V_i(z))$.
\end{proof}
\section{Energy estimates}\label{sec:energy}

Let $v$ be a locally Lipschitz weak solution of \eqref{general} with
$G_i$ satisfying \eqref{structure}. Throughout Sections \ref{sec:energy}-\ref{sec:continuity} we normalize
\begin{equation}\label{bound}
 z_i=\partial_i v,\qquad |z_i|\leq3\quad\text{a.e.},\qquad
 1\leq i\leq n .
\end{equation}

\begin{lm}\label{difference}
For every $i$, $V_i(z_i),G_i(z_i)\in\W(\Omega)$. Moreover, for $1\le j\le n$ set
$$E_j=\sum\limits_i|\partial_j V_i(z_i)|^2.$$
Then
\begin{equation}\label{3.5}
 \int_\Omega \varphi E_j\,dx\le-\sum_i\int_\Omega  z_j\,\partial_j G_i(z_i)\,\partial_i\varphi\,dx,
 \quad\forall~0\le\varphi\in\Lip_c(\Omega). 
\end{equation}
\end{lm}

\begin{proof}
Fix $\xi\in\R^n$ and $U\Subset\Omega$. For $h\ne0$ sufficiently small, we set
\[
 \delta_h^\xi f(x)=\frac{f(x+h\xi)-f(x)}{h},\qquad
 S_{h,i}(x)=S_i(z_i(x),z_i(x+h\xi)).
\]
By \eqref{2.3}, \eqref{2.4} and \eqref{bound},
\begin{equation}\label{deltahgv}
 \delta_h^\xi G_i(z_i)=S_{h,i}\partial_i\delta_h^\xi v,\qquad
 |\delta_h^\xi V_i(z_i)|^2\le S_{h,i}|\partial_i\delta_h^\xi v|^2 .
\end{equation}
Since $v$ solves \eqref{general}, we have
\begin{equation}\label{3.6}
 \sum_i\int_U S_{h,i}\partial_i\delta_h^\xi v\,\partial_i\psi\,dx=0.
\end{equation}
For $\eta\in\Lip_c(U)$, testing with
$\eta^2\delta_h^\xi v$ and using Young inequality, it follows that
\begin{align*}
 \int_U \eta^2\sum_i S_{h,i}|\partial_i\delta_h^\xi v|^2\,dx
 &=-2\int_U \eta\,\delta_h^\xi v\sum_i S_{h,i}\partial_i\delta_h^\xi v\,\partial_i\eta\,dx\\
 &\le\frac12\int_U \eta^2\sum_i S_{h,i}|\partial_i\delta_h^\xi v|^2\,dx
 +2L_0\int_U |\delta_h^\xi v|^2|D\eta|^2\,dx .
\end{align*}
Consequently,
\begin{equation*}
 \int_U \eta^2\sum_i|\delta_h^\xi V_i(z_i)|^2\,dx
 \le4L_0\int_U |\delta_h^\xi v|^2|D\eta|^2\,dx .
\end{equation*}
For any $U'\Subset U$ and $\eta=1$ on $U'$, since $|\delta_h^{e_j}v|\le3$, then we have
\[
 \int_{U'}\sum_i|\delta_h^{e_j}V_i(z_i)|^2\,dx
 \le 36L_0\int_U|D\eta|^2\,dx \qquad j=1,\cdots,n.
\]
Thus $V_i(z_i)\in\W(\Omega)$ by the difference quotient criterion. Then by Lemma \ref{lem.2.4}(5) we have
\begin{equation*}
    G_i(z_i)\in\W(\Omega),\qquad
 \partial_jG_i(z_i)=\sqrt{G_i'(z_i)}\,\partial_jV_i(z_i). 
\end{equation*}
In particular, for $\xi=e_j$, taking $\psi=\varphi\delta_h^{e_j}v$ in \eqref{3.6} with $0\le\varphi\in\Lip_c(U)$, by \eqref{deltahgv}, we obtain
\begin{align*}
 \int_U\varphi\sum_i|\delta_h^{e_j}V_i(z_i)|^2\,dx
 \le\sum_i\int_U\varphi S_{h,i}|\partial_i\delta_h^{e_j}v|^2\,dx=-\sum_i\int_U\delta_h^{e_j}v\,\delta_h^{e_j}G_i(z_i)\,\partial_i\varphi\,dx .
\end{align*}
Letting $h\to0$, then \eqref{3.5} follows.
\end{proof}

Bousquet and Brasco~\cite[Proposition~3.1]{BB} and Bousquet, Brasco,
Leone and Verde~\cite[Proposition~3.2]{BBLV} used Caccioppoli
inequalities involving two different partial derivatives. In the next
lemma we estimate $E_j$ on a level set of a directional derivative.
The important point is that only the values of $|\partial_j v|$ on
this set enter the estimate.

\begin{lm}\label{directional}
Fix $\xi\in\R^n$ and $k\in\R$. Let $T=(\xi\cdot Dv-k)_+$ and
let $\Psi:[0,\infty)\to\R$ be Lipschitz with $\Psi(0)=0$.
Suppose that $W=\Psi(T)\in W^{1,2}_{\rm loc}(\Omega)$. For every cutoff
$\eta$ we have
\begin{equation}\label{weighted}
 \int\eta^2\sum_i G_i'(z_i)|\partial_i W|^2
 \leq 4L_{0}\operatorname{Lip}(\Psi)^2\int T^2|D\eta|^2 .
\end{equation}
If for some $j$ and $A\geq0$, $|z_j|\leq A$ a.e. on $\{\xi\cdot Dv>k\}$, then
\begin{equation}\label{direction-estimate}
 \int\eta^2W^2 E_j
 \leq 40L_{0}A^2\operatorname{Lip}(\Psi)^2\int T^2|D\eta|^2 .
\end{equation}
\end{lm}

\begin{proof}
\textbf{Step 1. Estimates for the truncated difference quotients.}
Fix $\operatorname{supp}\eta\Subset U\Subset\Omega$ and set
\[
 T_h=(\delta_h^\xi v-k)_+,\qquad W_h=\Psi(T_h).
\]
Since $DT_h=\mathbf1_{\{\delta_h^\xi v>k\}}D\delta_h^\xi v$, testing \eqref{3.6}
with $\eta^2T_h$, then we have
\[
 \int_U \eta^2\sum_iS_{h,i}|\partial_iT_h|^2\,dx
 =-2\int_U \eta T_h\sum_iS_{h,i}\partial_iT_h\,\partial_i\eta\,dx .
\]
Then by Young inequality and $|\partial_iW_h|\le\Lip(\Psi)|\partial_iT_h|$, it follows that
\begin{equation}\label{3.11}
    \int_U \eta^2\sum_iS_{h,i}|\partial_iT_h|^2\,dx
 \le4L_0\int_U  T_h^2|D\eta|^2\,dx,
\end{equation}
 \begin{equation}\label{3.12}
     \int_U \eta^2\sum_iS_{h,i}|\partial_iW_h|^2\,dx
 \le4L_0\Lip(\Psi)^2\int_U  T_h^2|D\eta|^2\,dx .
 \end{equation}
As $h\to0$, $\delta_h^\xi v\to\xi\cdot Dv$ in $L^2(U)$. Thus
\[
 \|T_h-T\|_2\le\|\delta_h^\xi v-\xi\cdot Dv\|_2\to0,\qquad
 \|W_h-W\|_2\le\Lip(\Psi)\|T_h-T\|_2\to0 ,
\]
so the right side of \eqref{3.12} converges to that of \eqref{weighted}.

\medskip\noindent\textbf{Step 2. Passage to the limit in \eqref{3.12}.}
 Fix $0<d<1$ and set
\[
 \chi_d(t)=
 \begin{cases}
 0,& |t|\le d,\\[2pt]
 \dfrac{|t|-d}{d},& d<|t|<2d,\\[4pt]
 1,& |t|\ge 2d,
 \end{cases}\qquad
 \chi_i(t)=\begin{cases}
 \chi_d(t),&G_i'(0)=0,\\
 1,&G_i'(0)>0 .
 \end{cases}
\]
By Lemma \ref{difference}, $V_{i}(z_{i})\in W^{1,2}(U)$, then by Lemma \ref{lem.2.4}(6), $\chi_d(z_{i})\in W^{1,2}(U)$ which implies $\chi_i(z_{i})\in W^{1,2}(U)$. If $G'(0)=0$, 
$\chi_i(x)>0$ implies $|z_i(x)|>d$, then by \eqref{2.7} we obtain that on $\{\chi_i>0\}$,
\[
 S_{h,i}\ge
 \begin{cases}
 b_d,&G_i'(0)=0,\\
 \min\limits_{t\in[-3,3]}G_i'(t),&G_i'(0)>0
 \end{cases}
 >0 .
\]
and
\[
 \chi_i(z_i)^2\le 1\le
 \begin{cases}
 \dfrac{S_{h,i}}{b_d}, & G_i'(0)=0,\\[5pt]
 \dfrac{S_{h,i}}{\min\limits_{t\in[-3,3]}G_i'(t)}, & G_i'(0)>0.
 \end{cases}
\]
Thus $\chi_i(z_i)^2\le C(d)S_{h,i}$ in $U$. By \eqref{3.12} and $T_h\to T$ in $L^2(U)$,
\begin{align*}
 \|\eta\chi_i(z_i)\partial_iW_h\|_{L^2(U)}^2
 \le C(d)\int_U\eta^2 S_{h,i}|\partial_iW_h|^2\,dx
 \le 4L_0 C(d)\Lip(\Psi)^2\int_U T_h^2|D\eta|^2\,dx
 \le C(d,\eta),
\end{align*}
where $C(d,\eta)$ is independent of $h$. For every $\phi\in C_c^\infty(U)$,
\[
 \int_U\eta\chi_i(z_i)(\partial_i W_h-\partial_i W)\phi\,dx
 =-\int_U(W_h-W)\partial_i(\eta\chi_i(z_i)\phi)\,dx\longrightarrow0,\quad\text{as}~h\rightarrow0
\]
since $\partial_i(\eta\chi_i(z_i)\phi)\in L^2(U)$ and $W_{h}\rightarrow W$ in $L^{2}(u)$. This implies that
\begin{equation}\label{weakconver}
     \eta\chi_i(z_i)\partial_iW_h\rightharpoonup\eta\chi_i(z_i)\partial_iW
 \quad\text{in }L^2(U).
\end{equation}

Since $S_i$ is uniformly continuous on $[-3,3]^2$ and $S_i(s,s)=G_i'(s)$, then for every
$\varepsilon>0$ there exists $\delta>0$ such that
\[
 |t-s|\le\delta\quad\Longrightarrow\quad |S_i(s,t)-G_i'(s)|\le\varepsilon
 \qquad\forall~s,t\in[-3,3].
\]
Taking $s=z_i(x)$ and $t=z_i(x+h\xi)$, we obtain by Chebyshev's inequality
\begin{align*}
 |\{x\in U:|S_{h,i}(x)-G_i'(z_i(x))|>\varepsilon\}|
 &\le |\{x\in U:|z_i(x+h\xi)-z_i(x)|>\delta\}|\\
 &\le \delta^{-2}\int_U|z_i(x+h\xi)-z_i(x)|^2\,dx
 \rightarrow0,\quad \text{as}~h\rightarrow0.
\end{align*}
Thus we prove that $S_{h,i}\to G_i'(z_i)$ in measure on $U$. Then there is a subsequence such that $S_{h,i}\to G_i'(z_i)$ a.e.\ for all $i$.
For every $\psi\in L^2(U)$, dominated convergence theorem guarantees 
\[
 \|(\sqrt{S_{h,i}}-\sqrt{G_i'(z_i)})\psi\|_{L^2(U)}^2
 \le\int_U |S_{h,i}-G_i'(z_i)|\,|\psi|^2\,dx\longrightarrow0,\quad \text{as}~h\rightarrow0.
\]
since $S_{h,i},G_i'(z_i)\in[0,L_0]$ imply $|S_{h,i}-G_i'(z_i)|\le L_0$. Combining with \eqref{weakconver}, we obtain
\[
 \eta\chi_i(z_i)\partial_i W_h\sqrt{S_{h,i}}
 \rightharpoonup
 \eta\chi_i(z_i)\partial_i W\sqrt{G_i'(z_i)}\quad \text{in}~L^{2}(U).
\]
By weak lower semicontinuity, $0\le\chi_i(z_i)\le1$ and \eqref{3.12}, it follows that
\begin{align*}
 \int_U \eta^2\sum_i\chi_i(z_i)^2G_i'(z_i)|\partial_iW|^2\,dx
 \le\liminf_{h\to0}\int_U \eta^2\sum_i S_{h,i}|\partial_iW_h|^2\,dx
 \le4L_0\Lip(\Psi)^2\int_U  T^2|D\eta|^2\,dx .
\end{align*}

By the definition of $\chi_i$, we have $\chi_i(z_i)^2G_i'(z_i)\uparrow G_i'(z_i)$ a.e.\ as $d\rightarrow0$. Then monotone convergence theorem guarantees
\begin{align*}
 \int_\Omega\eta^2\sum_i G_i'(z_i)|\partial_iW|^2\,dx
 &=\lim_{d\rightarrow0}\int_U\eta^2\sum_i\chi_i(z_i)^2G_i'(z_i)|\partial_iW|^2\,dx\\
 &\le 4L_0\Lip(\Psi)^2\int_\Omega T^2|D\eta|^2\,dx,
\end{align*}
which proves \eqref{weighted}.

\textbf{Step 3. Proof of \eqref{direction-estimate}.}
Since $|W|\le\Lip(\Psi)T$ and $T$ is bounded, $W\in W^{1,2}(U)\cap L^\infty(U)$.
Thus $\varphi=\eta^2W^2\in W^{1,2}_0(U)$ with $D\varphi=2\eta W D(\eta W)$.
For small $h>0$, its mollifications $\varphi_h\in C_c^\infty(U)$ satisfy
\[
 0\le\varphi_h\le\|\varphi\|_{L^\infty(U)},\qquad
 \varphi_h\to\varphi\ \text{a.e. in }U,\qquad
 D\varphi_h\to D\varphi\ \text{in }L^2(U).
\]
Since $E_j\in L^1(U)$, $z_j\partial_jG_i(z_i)\in L^2(U)$, we apply \eqref{3.5} to $\varphi_h$, by dominated convergence theorem, it follows that
\[
 \int_U\eta^2W^2 E_j\,dx
 \le -2\sum_i\int_U z_j\eta W\,\partial_jG_i(z_i)\,\partial_i(\eta W)\,dx .
\]
Since $W=0$ on $\{T=0\}$ and $|z_j W|\le A|W|$.
Using Lemma \ref{lem.2.4}(5) and Cauchy--Schwarz inequality, we obtain
\begin{align*}
 \int_\Omega \eta^2W^2E_j\,dx
 &\le-2\int_\Omega  z_j\eta W\sum_i\partial_jV_i(z_i)
 \sqrt{G_i'(z_i)}\,\partial_i(\eta W)\,dx\\
 &\le2A\int_\Omega \eta|W|\sqrt{E_j}
 \left(\sum_iG_i'(z_i)|\partial_i(\eta W)|^2\right)^{1/2}\,dx\\
 &\le2A\left(\int_\Omega \eta^2W^2E_j\,dx\right)^{1/2}
 \left(\int_\Omega \sum_iG_i'(z_i)|\partial_i(\eta W)|^2\,dx\right)^{1/2}.
\end{align*}
 Then by \eqref{weighted}, we have
\begin{align*}
 \int_\Omega \eta^2W^2E_j\,dx
 &\le4A^2\int_\Omega \sum_iG_i'(z_i)|\partial_i(\eta W)|^2\,dx\\
 &\le8A^2\int_\Omega \eta^2\sum_iG_i'(z_i)|\partial_iW|^2\,dx
 +8A^2L_0\int_\Omega  W^2|D\eta|^2\,dx\\
 &\le40L_0 A^2\Lip(\Psi)^2\int_\Omega  T^2|D\eta|^2\,dx .
\end{align*}
This proves \eqref{direction-estimate}.
\end{proof}

\section{Estimates for level sets}\label{sec:levels}

We first bound a partial derivative from above in terms of the
measure of an upper level set. We take the truncations in the
variable $V_i(\partial_i v)$ so that Lemma~\ref{directional}
applies even when the levels cross zero.

\begin{lm}\label{coordinate}
Let $Q_R\Subset\Omega$. For any
$0<\varepsilon\leq1$ there exists $\nu=\nu(n,L_0,\kappa,\varepsilon)>0$
such that for $|\beta|\leq4$, $1\leq\ell\leq n$, $\sigma=\pm1$,
\begin{equation}\label{coordinate-bound}
 \frac{|Q_R\cap\{\sigma\partial_{i} v>\beta\}|}{|Q_R|}\leq\nu
 \quad\Longrightarrow\quad
 \esssup_{Q_{R/2}}\sigma\partial_{i} v\leq\beta+\varepsilon .
\end{equation}
\end{lm}

\begin{proof}
It suffices to consider $\sigma=1$, since $-v$ solves the equation
with $G_i(t)$ replaced by $-G_i(-t)$.
Fix $i\in\{1,\ldots,n\}$. For $\beta\le k\le\beta+\varepsilon$, we set
\[
 T=(z_i-k)_+,\quad W=(V_i(z_i)-V_i(k))_+,\quad
 \Psi(s)=V_i(\min\{k+s,5\})-V_i(k)\quad(s\ge0).
\]
Hence $W\in\W(Q_{R})$ and $|\partial_j W|^2
=\mathbf1_{\{z_i>k\}}|\partial_j V_i(z_i)|^2\le E_j$. Since $-4\le k\le5$ and $|z_i|\le3$, then 
\[
 W=\Psi(T),\quad \Lip(\Psi)\le\sqrt{L_0},\quad
 0\le W\le\sqrt{L_0}T,\quad T\le7\mathbf1_{\{z_i>k\}}.
\]
 For $\eta\in\Lip_c(Q_R)$, using \eqref{direction-estimate} with $\xi=e_i$ and $A=3$, we have
\begin{align*}
 \int_{Q_R} \eta^2W^2|DW|^2\,dx
 \le\sum_j\int_{Q_R} \eta^2W^2 E_j\,dx\le C(n,L_0)\int_{Q_R}  T^2|D\eta|^2\,dx.
 \end{align*}
 Hence
 \begin{align*}
 \int_{Q_R} |D(\eta W^2)|^2\,dx
 &\le2\int_{Q_R}  W^4|D\eta|^2\,dx+8\int_{Q_R} \eta^2W^2|DW|^2\,dx\\
 &\le C(n,L_0)\int_{Q_R\cap\{z_i>k\}}|D\eta|^2\,dx .
\end{align*}
By \eqref{2.6}, we set
\[
 m=V_i(\beta+\varepsilon)-V_i(\beta)
 \ge m_*:=\frac{\varepsilon}{2}\sqrt{\kappa(\varepsilon/4)}>0.
\]
Set $f=(V_i(z_i)-V_i(\beta))/(2m)$. For $0\le t<1/2$ choose
$k=V_i^{-1}(V_i(\beta)+2mt)$. Then
\[
 (f-t)_+=\frac{W}{2m},\qquad \{f>t\}=\{z_i>k\}.
\]
Thus
\[
 \int_{Q_R} |D(\eta(f-t)_+^2)|^2\,dx\le\frac{C(n,L_0)}{16m_*^4}
 \int_{Q_R\cap\{f>t\}}|D\eta|^2\,dx.
\]
This proves \eqref{coordinate-bound} by Lemma \ref{small-set} since $\{f>0\}=\{z_i>\beta\}$ and
$\{f>1/2\}=\{z_i>\beta+\varepsilon\}$.
.
\end{proof}

We next estimate the directional derivative $\zeta\cdot Dv$
associated with a supporting plane of $F$ in \eqref{height}.
For $a\in[-3,3]^n\setminus\{0\}$ we set
\[
 I_{1}=\{i:a_i\ne0\},\quad I_{2}=\{i:a_i=0\},\quad
 F(z)=|z|^2+\sum_i|z_i|,\quad
 \zeta_i=2a_i+\operatorname{sgn}(a_i),\quad\operatorname{sgn}(0)=0 .
\]
Since $|a_i|=\operatorname{sgn}(a_i)a_i$, we can straightly calculate
\begin{align*}
 F(z)-F(a)-\zeta\cdot(z-a)
 &=|z-a|^2+\sum_{i\in I_{2}}|z_i|
 +\sum_{i\in I_{1}}\big(|z_i|-\operatorname{sgn}(a_i)z_i\big)\\
 &\ge |z-a|^2+\sum_{i\in I_{2}}|z_i|.
\end{align*}
Hence if $F(Dv)\le F(a)+\omega$ on $Q$ and $H=\zeta\cdot a+\omega$, then
\begin{equation}\label{4.2}
 |Dv-a|^2+\sum_{i\in I_{2}}|z_i|\le H-\zeta\cdot Dv
 \quad\text{a.e. on }Q.
\end{equation}

\begin{lm}\label{cap}
Assume \eqref{4.2} holds on $Q$. Let $\delta>0$ satisfying
$\sqrt\delta\leq d:=\displaystyle\frac{1}{2}\min\limits_{a_i\ne0}|a_i|$ and 
$T=(\zeta\cdot Dv-H+\delta)_+$. Then $T\in W^{1,2}_{\rm loc}(Q)$ and
\begin{equation}\label{cap-energy}
 \int_Q |D(\eta T^2)|^2dx\leq C\delta^2\int_Q T^2|D\eta|^2dx
\end{equation}
for all $\eta\in\Lip_c(Q)$, where $C=C(n,L_0,\kappa,a)$.
\end{lm}

\begin{proof}
By \eqref{4.2}, $0\le T\le\delta$. On $\{T>0\}$ we have
\begin{equation}\label{4.4}
 |Dv-a|^2+\sum_{i\in I_{2}}|z_i|<\delta
 \ \Longrightarrow\
 \begin{cases}
 |z_i|\ge |a_i|-\sqrt\delta\ge |a_i|/2\ge d,&i\in I_{1},\\
 |z_i|\le\delta,&i\in I_{2} .
 \end{cases}
\end{equation}
Then we divide the following proof into two steps.

\textbf{Step 1. Estimate of $|\partial_j T|^2$.}
Since $\zeta_i=0$ for $i\in I_2$, we only need consider the components in $I_1$.
Fix $1\leq j\leq n$ and let $y=x+he_j$ with $x,y\in Q$. If $T(x)+T(y)>0$, \eqref{4.4} gives
$\max\{|z_i(x)|,|z_i(y)|\}\ge d$ for each $i\in I_1$. Thus by \eqref{2.7} we have for $i\in I_1$
\[
 |z_i(y)-z_i(x)|\le c_d^{-1}|V_i(z_i(y))-V_i(z_i(x))|.
\]
Then by Cauchy--Schwarz inequality, we have
\begin{equation}\label{4.4a}
 |\delta_h^{e_j}T|^2
 \le|\zeta|^2c_d^{-2}\sum_{i\in I_1}|\delta_h^{e_j}V_i(z_i)|^2 .
\end{equation}
If $T(x)=T(y)=0$, \eqref{4.4a} holds obviously.

Since $V_i(z_i)\in\W(Q)$, then $\delta_h^{e_j}V_i(z_i)\to\partial_jV_i(z_i)$
in $L^2(Q')$ for  $Q'\Subset Q$. Integrating \eqref{4.4a} gives that
\[
 \limsup_{h\to0}\int_{Q'}|\delta_h^{e_j}T|^2\,dx
 \le|\zeta|^2c_d^{-2}\sum_{i\in I_1}\int_{Q'}|\partial_j V_i(z_i)|^2\,dx<\infty .
\]
Thus $T\in\W(Q)$. Hence for every $1\leq j\leq n$.
\[
 |\partial_jT|^2\le|\zeta|^2c_d^{-2}\sum_{i\in I_1}|\partial_j V_i(z_i)|^2
 \le|\zeta|^2c_d^{-2}E_j\quad\text{a.e. in }Q.
\]

\textbf{Step 2. The energy estimate for $\eta T^2$.}
Apply Lemma \ref{directional} on $Q$ with $\xi=\zeta$, $k=H-\delta$ and $\Psi(s)=s$, so $W=T$. Now we claim that for every $1\leq j\leq n$,
\begin{equation*}
 \int_Q\eta^2T^2|\partial_jT|^2\,dx
 \le C\delta^2\int_Q T^2|D\eta|^2\,dx .
 \end{equation*}
If $j\in I_1$, then $G_j'(z_j)\ge\kappa(d)$ on $\{T>0\}$ by \eqref{4.4}.
Thus $T^2\le\delta^2 G_j'(z_j)/\kappa(d)$ in $Q$, and \eqref{weighted} gives
\begin{align*}
 \int_Q\eta^2T^2|\partial_jT|^2\,dx
 \le\frac{\delta^2}{\kappa(d)}\int_Q\eta^2G_j'(z_j)|\partial_jT|^2\,dx\le\frac{4L_0\delta^2}{\kappa(d)}\int_Q T^2|D\eta|^2\,dx .
\end{align*}
If $j\in I_2$, $|z_j|\le\delta$ on $\{T>0\}$ by \eqref{4.4}.
By Step 1 and using \eqref{direction-estimate} with $A=\delta$, it follows that
\begin{align*}
 \int_Q\eta^2T^2|\partial_jT|^2\,dx
 \le|\zeta|^2c_d^{-2}\int_Q\eta^2T^2E_j\,dx\le40L_0|\zeta|^2c_d^{-2}\delta^2\int_Q T^2|D\eta|^2\,dx .
\end{align*}
We prove the claim. Finally, since $T\le\delta$, we have
\begin{align*}
 \int_Q|D(\eta T^2)|^2\,dx
 &\le 2\int_Q T^4|D\eta|^2\,dx
 +8\sum_{j=1}^n\int_Q\eta^2T^2|\partial_jT|^2\,dx\\
 &\le(2+8nC)\delta^2\int_Q T^2|D\eta|^2\,dx ,
\end{align*}
which proves \eqref{cap-energy}.
\end{proof}

We now use the level set argument from Wang's proof of De Giorgi's
theorem~\cite[Lemmas~5 and~8, proof of Theorem~2]{Wang}.
Consider the levels $H-2^{-j}\delta$, $0\leq j\leq N$.
If $\esssup_{Q_{R/2}}\zeta\cdot Dv$ is sufficiently close to $H$,
Lemma~\ref{small-set} shows that $\zeta\cdot Dv$ exceeds the last
level on a fixed fraction of $Q_R$. If the set
$\{\zeta\cdot Dv\leq H-\delta\}$ were also large, \eqref{cap-energy}
and the Poincar\'e inequality would force each of the $N$ disjoint
sets between consecutive levels to occupy a fixed fraction of $Q_R$.
This is impossible for large $N$.

\begin{lm}\label{halves}
Suppose that \eqref{4.2} holds on $Q_{2R}$. Let $0<\gamma<1$
and $\delta>0$ satisfying
$\sqrt\delta\leq \displaystyle\frac{1}{2}\min\limits_{a_i\ne0}|a_i|$.
There exists $\theta=\theta(n,L_0,\kappa,a,\gamma)>0$ such that
\begin{equation}\label{peak}
 \esssup_{Q_{R/2}} \zeta\cdot Dv>H-\theta\delta
 \quad\Longrightarrow\quad
 \big|Q_R\cap\{\zeta\cdot Dv\leq H-\delta\}\big|\leq\gamma |Q_R| .
\end{equation}
\end{lm}

\begin{proof}
Fix an integer $N\ge1$. Following \cite[Lemmas~5 and~8]{Wang}, we aim to prove
\begin{equation}\label{4.5a}
 \esssup_{Q_{R/2}}\zeta\cdot Dv>H-\frac{\delta}{2^{N+1}}
 \quad\Longrightarrow\quad
 \frac{|Q_R\cap\{\zeta\cdot Dv\le H-\delta\}|}{|Q_R|}
 \le\frac{C}{\nu\sqrt N},
 \end{equation}
where $C,\nu>0$ depend only on $n,L_0,\kappa$ and $a$. We divide the proof into following two steps.

\textbf{Step 1. A lower bound for measure of $\{W_N>0\}$.}
For $j=0,\ldots,N$, set
\[
 W_j=\frac{(\zeta\cdot Dv-H+2^{-j}\delta)_+}{2^{-j}\delta}.
\]
By \eqref{4.2} and Lemma \ref{cap}, $0\le W_j\le1$ and $W_j\in\W(Q_{2R})$.
For $0\le t<1/2$,
\[
 2^{-j}\delta(W_j-t)_+
 =\big(\zeta\cdot Dv-H+2^{-j}\delta(1-t)\big)_+ .
\]
For $0\le\eta\le1$, $\eta\in\Lip_c(Q_{2R})$, applying \eqref{cap-energy} with $2^{-j}\delta(1-t)$ in place of $\delta$, it follows that
\begin{equation}\label{4.6}
 \int_{Q_{2R}}|D(\eta(W_j-t)_+^2)|^2\,dx
 \le C(1-t)^2\int_{Q_{2R}}(W_j-t)_+^2|D\eta|^2\,dx
 \le C\int_{Q_{2R}\cap\{W_j>t\}}|D\eta|^2\,dx .
\end{equation}
The above estimate is uniform in $j$ and $N$. Especially taking $j=N$, since
the hypothesis in \eqref{4.5a} implies that $\esssup\limits_{Q_{R/2}}W_N>1/2$, by Lemma \ref{small-set}, it follows that
\begin{equation}\label{4.7}
 \left|Q_R\cap\left\{\zeta\cdot Dv>H-2^{-N}\delta\right\}\right|
 =|Q_R\cap\{W_N>0\}|>\nu|Q_R| .
\end{equation}

\textbf{Step 2. An upper bound for the measure of the lower level set.}
The $N$ sets
\[
 Q_R\cap\{0<W_j<1/2\}
 =Q_R\cap\{H-2^{-j}\delta<\zeta\cdot Dv<H-2^{-(j+1)}\delta\},\quad 0\le j<N,
\]
are disjoint. There exists $j<N$ such that
\begin{equation}\label{wj}
|Q_R\cap\{0<W_j<1/2\}|\le \frac{|Q_R|}{N}.
\end{equation}
We set
\[
 S=\min\{1,4W_j^2\},\qquad \bar S=\frac1{|Q_R|}\int_{Q_R}S\,dx .
\]
Since $j+1\le N$, $\{W_N>0\}\subseteq\{W_j>1/2\}\subseteq\{S=1\}$. By \eqref{4.7} we have
\begin{equation}\label{bars}\bar S\ge \frac{|Q_R\cap\{W_N>0\}|}{|Q_R|}\ge\nu.
\end{equation}

Now we choose $\eta\in\Lip_c(Q_{2R})$ with$\eta=1$ on $Q_R$ and $|D\eta|\le C/R$.
Since $DS=4\mathbf1_{\{0<W_j<1/2\}}D(W_j^2)$, using \eqref{4.6} with $t=0$, we have
\begin{equation}\label{ds}
 \int_{Q_R}|DS|^2\,dx\le16\int_{Q_{2R}}|D(\eta W_j^2)|^2\,dx
 \le C\int_{Q_{2R}}W_j^2|D\eta|^2\,dx
 \le\frac{C|Q_{2R}|}{R^2}.
\end{equation}
On $\{\zeta\cdot Dv\le H-\delta\}$, $S=0$. By Poincar\'e inequality, combining with \eqref{wj}, \eqref{bars} and \eqref{ds}, we have
\begin{align*}
 \nu|Q_R\cap\{\zeta\cdot Dv\le H-\delta\}|
 &\le\int_{Q_R}|S-\bar S|\,dx
 \le CR\int_{Q_R\cap\{0<W_j<1/2\}}|DS|\,dx\\
 &\le CR\left(\frac{|Q_R|}{N}\right)^{1/2}
 \left(\frac{2^n|Q_R|}{R^2}\right)^{1/2}
 \le\frac{C|Q_R|}{\sqrt N}.
\end{align*}
Now choose $N$ with $C/(\nu\sqrt N)\le\gamma$. Then \eqref{4.5a} implies \eqref{peak} with $\theta=2^{-N-1}$.
\end{proof}

\section{Continuity of the gradient}\label{sec:continuity}
In this section we prove Theorem \ref{continuous}. Fix
$x_0\in\Omega$ and write
\[
 \Phi(r)=\esssup_{Q_r}F(Dv).
\]
We shall show that if $\Phi(4r)-\Phi(r)$ is sufficiently small,
then each partial derivative of $v$ has small oscillation on $Q_r$.
To this end, we first combine the estimates in Section \ref{sec:levels}
to obtain the following lemma.

\begin{lm}\label{neighborhood}
Let $a\in[-3,3]^n$ and $0<\varepsilon\leq1$. There exists
$\tau_{a}=\tau_{a}(n,L_0,\kappa,a,\varepsilon)>0$ such that if
$Q_{4r}\Subset\Omega$ and
\begin{equation}\label{near-conditions}
 \essinf_{Q_r}|Dv-a|<\tau_{a},\qquad
 \Phi(4r)\leq F(a)+\tau_{a},
\end{equation}
then
\begin{equation}\label{near-conclusion}
 \esssup_{Q_r}|\partial_i v-a_i|\leq\varepsilon,
 \qquad 1\leq i\leq n.
\end{equation}
\end{lm}

\begin{proof}
If $a=0$, taking $\tau_{a}=\varepsilon^2$, we have
\[
 |Dv|^2\leq F(Dv)\leq\Phi(4r)\leq\varepsilon^2
 \quad\text{a.e. in }Q_{4r},
\]
which proves the conclusion.

Suppose $a\ne0$ and set
\[
 \delta=\frac14\min\left\{\varepsilon^2,
 \min_{a_i\ne0}|a_i|^2\right\}.
\]
Let $0<\nu<1$ be the constant in Lemma \ref{coordinate} with
$\varepsilon/2$ in place of $\varepsilon$, decreasing $\nu$ if
necessary. Let $\theta$ be the constant in Lemma \ref{halves}
with $\gamma=\nu$. For $\zeta_i=2a_i+\sgn(a_i)$, we take
\[
 \tau_{a}=\frac{\theta\delta}{1+|\zeta|},\qquad
 H=\zeta\cdot a+\tau_{a}.
\]
Since $\Phi(4r)\leq F(a)+\tau_{a}$, we have
\begin{align*}
 |Dv-a|^2+\sum_{a_i=0}|\partial_i v|
 &\leq F(Dv)-F(a)-\zeta\cdot(Dv-a)\\
 &\leq\tau_{a}-\zeta\cdot(Dv-a)
 =H-\zeta\cdot Dv,\quad\text{a.e.~in~}Q_{4r}.
\end{align*}
On the other hand, since $\essinf\limits_{Q_r}|Dv-a|<\tau_{a}$, we have
\begin{align*}
 \esssup_{Q_r}\zeta\cdot Dv
 \geq\zeta\cdot a-|\zeta|\essinf_{Q_r}|Dv-a|>\zeta\cdot a-|\zeta|\tau_{a}
 =H-\theta\delta.
\end{align*}
Applying Lemma \ref{halves} with $R=2r$, we obtain
\[
 \big|Q_{2r}\cap\{\zeta\cdot Dv\leq H-\delta\}\big|
 \leq\nu|Q_{2r}|.
\]
Since
\[
 H-\zeta\cdot Dv\geq|Dv-a|^2\geq\frac{\varepsilon^2}{4}
 \geq\delta
 \quad\text{on }\{|Dv-a|\geq\varepsilon/2\},
\]
it follows that
\[
 \big|Q_{2r}\cap\{|Dv-a|\geq\varepsilon/2\}\big|
 \leq\nu|Q_{2r}|.
\]

For each $1\leq i\leq n$ and $\sigma=\pm1$, take
$\beta=\sigma a_i+\varepsilon/2$. Then $|\beta|\leq4$ and
\[
 \big|Q_{2r}\cap\{\sigma\partial_i v>\beta\}\big|
 \leq\big|Q_{2r}\cap\{|Dv-a|\geq\varepsilon/2\}\big|
 \leq\nu|Q_{2r}|.
\]
By Lemma \ref{coordinate}, we obtain
\[
 \esssup_{Q_r}\sigma\partial_i v
 \leq\beta+\varepsilon/2=\sigma a_i+\varepsilon.
\]
which implies \eqref{near-conclusion}.
\end{proof}

The constant $\tau$ in Lemma \ref{neighborhood} depends on $a$.
By a finite covering of $[-3,3]^n$, we can remove this dependence
and obtain the following oscillation estimate.

\begin{lm}\label{drop}
For any $0<\varepsilon\leq1$, there exists
$\tau=\tau(n,L_0,\kappa,\varepsilon)>0$ such that if
$Q_{4r}\Subset\Omega$ and $\Phi(4r)-\Phi(r)\leq\tau$, then
\begin{equation}\label{scalar-drop}
 \max_{1\leq i\leq n}\osc_{Q_r}\partial_i v\leq\varepsilon.
\end{equation}
\end{lm}

\begin{proof}
For each $a\in[-3,3]^n$, let $\tau_a$ be the constant in
Lemma \ref{neighborhood} with $\varepsilon/2$ in place of
$\varepsilon$. By the continuity of $F$, we can choose
$0<\rho_a<\tau_a$ such that
\[
 F(z)<F(a)+\frac{\tau_a}{3}
 \qquad\text{for all }z\in B_{\rho_a}(a).
\]
By compactness, there exists a finite set $A\subset[-3,3]^n$
such that
\[
 [-3,3]^n\subset\bigcup_{a\in A}B_{\rho_a}(a).
\]
Take
\[
 \tau=\frac13\min_{a\in A}\tau_a>0.
\]

Suppose $\Phi(4r)-\Phi(r)\leq\tau$. By the definition of
$\Phi(r)$, we have
\[
 \big|Q_r\cap\{F(Dv)>\Phi(r)-\tau\}\big|>0.
\]
Since $Dv\in[-3,3]^n$ a.e. and the covering is finite,
there exists $a\in A$ such that
\[
 \big|Q_r\cap\{F(Dv)>\Phi(r)-\tau\}
 \cap\{|Dv-a|<\rho_a\}\big|>0.
\]
Consequently,
\[
 \essinf_{Q_r}|Dv-a|\leq\rho_a<\tau_a
\]
and
\[
 \Phi(4r)\leq\Phi(r)+\tau
 <F(a)+\frac{\tau_a}{3}+2\tau
 \leq F(a)+\tau_a.
\]
Applying Lemma \ref{neighborhood}, we obtain
\[
 \osc_{Q_r}\partial_i v
 \leq2\esssup_{Q_r}|\partial_i v-a_i|
 \leq\varepsilon,\qquad 1\leq i\leq n.
\]
This proves \eqref{scalar-drop}.
\end{proof}

We shall also use the following consequence of Lemma~\ref{drop}
in Section~\ref{sec:iteration}.

\begin{lm}[Uniform oscillation estimate]\label{uniform-oscillation}
Let $v$ be a locally Lipschitz weak solution of
\[
 \sum_{i=1}^n\partial_i G_i(\partial_i v)=0
 \quad\text{in }Q_s(x_0),
 \qquad \|\partial_i v\|_{L^\infty(Q_s(x_0))}\le1
 \quad(1\le i\le n).
\]
Assume \eqref{structure} and suppose that for every $i$,
\[
 0\le G_i'(t)\le L_0\quad (|t|\le5),\qquad
 G_i'(t)\ge\kappa(d)\quad (0<d\le |t|\le5).
\]
Then for every $0<\varepsilon\le1$, there exists
$\rho=\rho(n,L_0,\kappa,\varepsilon)\in(0,1/2)$ such that
\begin{equation}\label{common-radius}
 \max_{1\le i\le n}\osc_{Q_{\rho s}(x_0)}\partial_i v
 \le\varepsilon.
\end{equation}
\end{lm}

\begin{proof}
Let $\tau$ be given by Lemma~\ref{drop} and take
$N$ to be the least integer greater than $2n/\tau$.
Set $r_j=4^{-j}s/2$ for $j=0,\ldots,N$.
Since $0\le F(Dv)\le2n$, we have
\begin{align*}
 \sum_{j=1}^N\big(\Phi(4r_j)-\Phi(r_j)\big)
 =\Phi(r_0)-\Phi(r_N)\le2n<N\tau.
\end{align*}
Hence there exists $1\le j\le N$ such that
\[
 \Phi(4r_j)-\Phi(r_j)\le\tau.
\]
By Lemma~\ref{drop}, we obtain
\[
 \max_{1\le i\le n}\osc_{Q_{r_j}(x_0)}\partial_i v
 \le\varepsilon.
\]
Since $r_N\le r_j$, taking $\rho=4^{-N}/2$ gives
\eqref{common-radius}.
\end{proof}
Now we are ready to prove interior $C^{1}$ regularity.
\begin{proof}[Proof of Theorem \ref{continuous}]
Let $B_R(x_0)\Subset\Omega$
and $\|Du\|_{L^\infty(B_R(x_0))}\leq M$. WLOG, we may assume $R=M=1$. Otherwise, set
\[
 v(x)=\frac{u(x_0+Rx)}{MR},\qquad
 \widetilde G_i(t)=\frac{G_i(Mt)-G_i(0)}{M},\quad |t|\leq1.
\]
Extend each $\widetilde G_i$ outside $[-1,1]$ by its tangent
lines at the endpoints. Then $|Dv|\leq1$ a.e. in $B_1$ and
$v$ is a weak solution of
\[
 \sum_{i=1}^n\partial_i\widetilde G_i(\partial_i v)=0
 \qquad\text{in }B_1.
\]
Since $\widetilde G_i'(t)=G_i'(Mt)$ for $|t|\leq1$, the extended
functions $\widetilde G_i$ satisfy \eqref{structure} and depend
only on $M$ and the restrictions of $G_i'$ to $[-M,M]$.
For simplicity, we still denote the normalized solution and
coefficients by $u$ and $G_i$, respectively.

Since $Q_{1/(2\sqrt n)}(x)\subset B_1$ for every $x\in B_{1/2}$,
by Lemma \ref{uniform-oscillation}, for any $0<\varepsilon\leq1$,
there exists $\delta=\delta(n,L_0,\kappa,\varepsilon)>0$ such that
\[
 \max_{1\leq i\leq n}\osc_{B_\delta(x)}\partial_i u
 \leq\varepsilon
 \qquad\text{for all }x\in B_{1/2}.
\]
In particular,
\[
 \lim_{r\rightarrow0}\osc_{B_r(x)}\partial_i u=0.
\]
Fix $x\in B_{1/2}$. Since the balls $B_r(x)$ are nested, we have
\[
 \lim_{r\rightarrow0}\essinf_{B_r(x)}\partial_i u
 =\lim_{r\rightarrow0}\esssup_{B_r(x)}\partial_i u
 =:a_i.
\]
Writing $a=(a_1,\ldots,a_n)$, we obtain
\[
 \lim_{r\rightarrow0}\esssup_{B_r(x)}|Du-a|=0.
\]

Take the locally Lipschitz representative of $u$ and let $u_h$
be its standard mollification. For $y\in B_r(x)$ and
$0<h<r-|y-x|$, we have
\begin{align*}
 |u_h(y)-u_h(x)-a\cdot(y-x)|
 &\leq |y-x|\int_0^1|Du_h(x+t(y-x))-a|\,dt\\
 &\leq |y-x|\esssup_{B_r(x)}|Du-a|.
\end{align*}
Letting $h\rightarrow0$, we obtain
\[
 |u(y)-u(x)-a\cdot(y-x)|
 \leq |y-x|\esssup_{B_r(x)}|Du-a|.
\]
Hence $u$ is differentiable at $x$ and $Du(x)=a$.

For $x,y\in B_{1/2}$ with $|x-y|<\delta$, we have
$B_r(y)\subset B_\delta(x)$ for all sufficiently small $r>0$.
By the above characterization of the partial derivatives,
\[
 |\partial_i u(x)-\partial_i u(y)|
 \leq\osc_{B_\delta(x)}\partial_i u\leq\varepsilon.
\]
Consequently,
\[
 |Du(x)-Du(y)|\leq\sqrt n\,\varepsilon,
\]
which proves that $u\in C^1(B_{1/2})$.

For $0\leq t\leq1$, set
\[
 \omega(t)=\sup\big\{|Du(x)-Du(y)|:
 x,y\in B_{1/2},\ |x-y|\leq t\big\},
\]
where the supremum is also taken over all weak solutions $u$
of \eqref{general} in $B_1$ with the fixed coefficients $G_i$
and $\|Du\|_{L^\infty(B_1)}\leq1$. 
Hence $\omega$ is a modulus of continuity. Scaling back gives
\eqref{gradient-modulus} with the stated dependence of $\omega$.
Since $B_R(x_0)\Subset\Omega$ is arbitrary, we conclude that
$u\in C^1(\Omega)$.
\end{proof}

\begin{rem}[Dependence on the gradient bound]
For $B_R=B_R(x_0)$ the bound $\|Du\|_{L^\infty(B_R)}\leq M$ gives
\[
 \|u-u(x_0)\|_{L^\infty(B_{R/2})}
 +R\|Du\|_{L^\infty(B_{R/2})}\leq\tfrac32 RM.
\]
Under \eqref{structure} alone, a bound on $\|u\|_{L^\infty(B_R)}$
does not give an interior gradient bound, even for smooth solutions
of a fixed equation.

Indeed, take $G_i=G$ for every $i$, where
\[
 G(t)=\int_0^t\frac{ds}{\max\{1,|s|\}^4}.
\]
For $0<a\leq1/2$ let $f_a$ be the smooth inverse of
$t\mapsto\int_0^t\sqrt{a^2+s^2}\,ds$. In $Q_{1/4}=(-1/4,1/4)^n$ set
\[
 g(x_2)=\sqrt{1+x_2^2},\qquad
 u_a(x)=f_a(x_1)g(x_2).
\]
By the definition of $f_a$,
\[
 |x_1|=\int_0^{|f_a(x_1)|}\sqrt{a^2+s^2}\,ds
 \geq\frac12 f_a(x_1)^2,\qquad
 f_a'=\frac{1}{\sqrt{a^2+f_a^2}} .
\]
Thus $a^2+f_a^2<3/4$ and $1\leq g^2<17/16$ in $Q_{1/4}$, so
$|u_a|^2<17/32$ and
\[
 \partial_1u_a=\frac{g}{\sqrt{a^2+f_a^2}}>1,\qquad
 |\partial_2u_a|=\frac{|f_a x_2|}{g}<1 .
\]
Since $G(t)=t$ for $|t|\leq1$ and
$G(t)=1+\int_1^t s^{-4}\,ds=4/3-1/(3t^3)$ for $t>1$, we get
\[
 G(\partial_1u_a)=\frac43-\frac{(a^2+f_a^2)^{3/2}}{3g^3},
 \qquad G(\partial_2u_a)=f_a g'.
\]
Using $\frac{d}{dx_1}(a^2+f_a^2)^{3/2}
=3\sqrt{a^2+f_a^2}\,f_af_a'=3f_a$ and $g''=g^{-3}$, we find
\[
 \partial_1G(\partial_1u_a)=-\frac{f_a}{g^3},
 \qquad \partial_2G(\partial_2u_a)=\frac{f_a}{g^3}.
\]
Thus $u_a$ solves \eqref{general} in $Q_{1/4}$ and
$\|u_a\|_{L^\infty(B_{1/8}(0))}\leq1$, while
$\partial_1u_a(0)=1/a\to\infty$ as $a\rightarrow0$.
\end{rem}

\section{Oscillation decay for the partial derivatives}\label{sec:iteration}
Having established the continuity of the gradient, we now turn
to the H\"older estimate in Theorem \ref{main}.
Throughout this section let $\Lambda$ and $p_i$ be as in
\eqref{power} and set $P=\max\limits_i p_i$. We consider locally Lipschitz
weak solutions of
\begin{equation}\label{normalized}
 \sum_{i=1}^n\partial_i H_i(\partial_i v)=0\quad\text{in }Q_1,
 \qquad \|\partial_i v\|_{L^\infty(Q_1)}\le1,\quad \forall~1\le i\le n.
\end{equation}
For each $i$, assume that $H_i\in C^1(\R)$ satisfies one of the
following bounds for all $s\in\R$.
\begin{equation}\label{mixed-bounds}
 \begin{aligned}
 \Lambda^{-1}|s|^{p_i-2}\le H_i'(s)&\le\Lambda |s|^{p_i-2}
      &&\text{(degenerate, $p_i>2$)},\\
 \Lambda^{-1}8^{2-P}\le H_i'(s)&\le\Lambda
      &&\text{(uniformly elliptic)}.
 \end{aligned}
\end{equation}

In a degenerate direction we reduce the bound for $|\partial_i v|$
as long as $|\partial_i v(0)|$ is small. Otherwise
\eqref{common-radius} keeps $\partial_i v$ away from zero on a
smaller cube. We can then subtract $\partial_i v(0)x_i$ and treat
this direction as uniformly elliptic at all subsequent scales.

\begin{lm}\label{step}
There exists $\rho\in(0,1/2)$, depending only on $n,\Lambda$ and
the exponents such that if $v$ is a locally
Lipschitz weak solution of \eqref{normalized}
and for each $i$,  $H_i\in C^1(\R)$ satisfies one of \eqref{mixed-bounds} for all $s\in\R$.
then for $b=Dv(0)$,
\begin{equation}\label{small-oscillation}
 \max_{1\le i\le n}\sup_{Q_\rho}|\partial_i v-b_i|\le\frac18.
\end{equation}
For $1\le i\le n$, set
\begin{equation}\label{scales}
 (c_i,m_i)=
 \begin{cases}
 (0,2^{-2/p_i}),&\text{if direction $i$ is degenerate and $|b_i|\le1/4$},\\
 (b_i,1/2),&\text{otherwise},
 \end{cases}
\end{equation}
then the function
\begin{equation}\label{rescaling}
 w(y)=\frac{2}{\rho}\big[v(Ly)-v(0)-c\cdot Ly\big],\qquad
 (Ly)_i=\frac{\rho}{2m_i}y_i,\quad y\in Q_1,
\end{equation}
is a weak solution of
\[
 \sum_{i=1}^n\partial_i\widehat H_i(\partial_i w)=0\quad\text{in }Q_1,
 \qquad \|\partial_i w\|_{L^\infty(Q_1)}\le1\quad(1\le i\le n),
\]
where $\widehat H_i\in C^1(\R)$ and for all $s\in\R$,
\[
 \begin{aligned}
 \Lambda^{-1}|s|^{p_i-2}\le\widehat H_i'(s)&\le\Lambda|s|^{p_i-2}
     &&\text{if }m_i>1/2,\\
 \Lambda^{-1}8^{2-P}\le\widehat H_i'(s)&\le\Lambda
     &&\text{if }m_i=1/2.
 \end{aligned}
\]
Moreover, if $m_i=1/2$, then $\partial_i w(0)=0$.
\end{lm}

\begin{proof}
For $0<d\le |s|\le5$,
\[
 \min\{d,1/8\}^{P-2}\le\min\{d,1/8\}^{p_i-2}
 \le |s|^{p_i-2}\le5^{P-2}.
\]
Thus in both cases of \eqref{mixed-bounds} we may take
\[
 L_0=\Lambda 5^{P-2},\qquad
 \kappa(d)=\Lambda^{-1}\min\{d,1/8\}^{P-2}
\]
in the bounds of Section~\ref{sec:prelim}. Take $\rho$ from
\eqref{common-radius} with $\varepsilon=1/8$. By
Theorem~\ref{continuous}, $Dv$ is continuous. Hence
\[
 \sup_{Q_\rho}|\partial_i v-b_i|
 \le\osc_{Q_\rho}\partial_i v\le\frac18.
\]

We first estimate the partial derivatives of $w$ in $Q_1$.
By \eqref{scales}, $m_i\ge1/2$ and $|b_i-c_i|\le1/4$.
Hence $LQ_1\subseteq Q_\rho$ and
\[
 \begin{aligned}
 |\partial_i w(y)|
 =m_i^{-1}|\partial_i v(Ly)-c_i|\le2\big(|\partial_i v(Ly)-b_i|+|b_i-c_i|\big)
 \le2\big(\frac18+\frac14\big)=\frac34.
 \end{aligned}
\]
If direction $i$ is degenerate and $|b_i|>1/4$, then
\[
 \sgn(b_i)\partial_i v\ge |b_i|-|\partial_i v-b_i|>\frac18
 \qquad\text{in }Q_\rho.
\]
On the interval $\sgn(b_i)[1/8,1]$ we have
\[
 \Lambda^{-1}8^{2-P}\le\Lambda^{-1}8^{2-p_i}\le H_i'\le\Lambda.
\]
Extend $H_i$ from this interval by its tangent lines at the two
endpoints and denote the extension by $\widetilde H_i$. For the
remaining indices take $\widetilde H_i=H_i$. The extension leaves
$H_i(\partial_i v)$ unchanged on $Q_\rho$. Since each tangent line
has the slope of $H_i$ at the corresponding endpoint, then 
\begin{equation}\label{Htilde}
 \Lambda^{-1}8^{2-P}\le\widetilde H_i'(s)\le\Lambda
 \qquad(s\in\R,\ m_i=1/2).
\end{equation}

We next derive the equation that $w$ satisfies. For
$\varphi\in C_c^\infty(Q_1)$ take $\psi(x)=\varphi(L^{-1}x)$ on
$LQ_1$ and extend $\psi$ by zero. Then $\psi\in C_c^\infty(Q_\rho)$
and
\[
 \partial_i\psi(Ly)=\frac{2m_i}{\rho}\partial_i\varphi(y),
 \qquad \partial_i v(Ly)=c_i+m_i\partial_i w(y).
\]
Testing \eqref{normalized} with $\psi$ and changing variables, it follows that
\[
 \begin{aligned}
 0=\sum_i\int_{LQ_1}\widetilde H_i(\partial_i v)\,\partial_i\psi\,dx=\frac{2\det L}{\rho}\sum_i m_i\int_{Q_1}
     \widetilde H_i(c_i+m_i\partial_i w)\,\partial_i\varphi\,dy.
 \end{aligned}
\]
Multiplying the above equality by $2\rho/\det L$ and use $\displaystyle\int_{Q_1}\partial_i\varphi\,dy=0$.
We obtain that
$$\sum_i\int_{Q_1}\widehat H_i(\partial_i w)\,\partial_i\varphi\,dy=0,
$$
where
\begin{equation}\label{new-coefficients}
 \begin{aligned}
 \widehat H_i(s)&=4m_i\big[\widetilde H_i(c_i+m_i s)-\widetilde H_i(c_i)\big],\\
 \widehat H_i'(s)&=4m_i^2\widetilde H_i'(c_i+m_i s).
 \end{aligned}
\end{equation}
If $m_i>1/2$, then $c_i=0$, $\widetilde H_i=H_i$ and
$4m_i^{p_i}=1$. Hence
\[
 \Lambda^{-1}|s|^{p_i-2}
 =4m_i^2\Lambda^{-1}|m_i s|^{p_i-2}
 \le\widehat H_i'(s)
 \le4m_i^2\Lambda|m_i s|^{p_i-2}
 =\Lambda|s|^{p_i-2}.
\]
If $m_i=1/2$, then $c_i=b_i$ and
\[
 \partial_i w(0)=2(\partial_i v(0)-b_i)=0,\qquad
 \widehat H_i'(s)=\widetilde H_i'(b_i+s/2).
\]
Then by \eqref{Htilde}, we prove the lemma.
\end{proof}

All the rectangles in Lemma~\ref{step} contain a fixed cube, even when their side lengths vary.

\begin{lm}[Oscillation decay]\label{oscillation-decay}
Let $v$ be a locally Lipschitz weak solution of \eqref{normalized}.
For each $i$, suppose that $H_i\in C^1(\R)$ satisfies one of (\ref{mixed-bounds}). Take $\rho$ from Lemma~\ref{step} and set
$\rho_*=\rho\,2^{2/P-1}$. Then for every integer $j\ge0$,
\begin{equation}\label{decay}
 \osc_{Q_{\rho_*^j}}\partial_i v\le 2^{1-2j/p_i},
 \qquad1\le i\le n.
\end{equation}
The radius $\rho_*$ depends only on $n,\Lambda$ and the exponents.
\end{lm}

\begin{proof}
We prove \eqref{decay} by induction on $j$. For $j=0$,
$\osc\limits_{Q_1}\partial_i v\le2$ by \eqref{normalized}.

Assume that for a fixed $j\ge0$, \eqref{decay} holds for every
solution of \eqref{normalized} with coefficients satisfying
\eqref{mixed-bounds}. Let $w$ be the function in \eqref{rescaling}.
By Lemma~\ref{step}, $w$ satisfies the same hypotheses. Applying
the induction hypothesis to $w$ with the same $\rho_*$, we obtain
\[
 \osc_{Q_{\rho_*^j}}\partial_i w\le 2^{1-2j/p_i},
 \qquad1\le i\le n.
\]

By \eqref{scales} and $p_i\le P$,
\[
 m_i\le2^{-2/p_i},\qquad
 \frac{\rho}{2m_i}\ge\rho\,2^{2/p_i-1}\ge\rho_*.
\]
Hence $Q_{\rho_*^{j+1}}\subseteq LQ_{\rho_*^j}$. Since
$\partial_i v(Ly)=c_i+m_i\partial_i w(y)$, scaling back gives
\begin{align*}
 \osc_{Q_{\rho_*^{j+1}}}\partial_i v
 \le\osc_{LQ_{\rho_*^j}}\partial_i v
 =m_i\osc_{Q_{\rho_*^j}}\partial_i w\le2^{-2/p_i}\,2^{1-2j/p_i}
 =2^{1-2(j+1)/p_i}.
\end{align*}
This proves \eqref{decay} for $j+1$.
\end{proof}

\section{The interior H\"older estimate}\label{sec:holder}

We choose the length scales so that the rescaled coefficients
satisfy \eqref{power} with the same $\Lambda$ at every point of
$B_{R/2}$.

\begin{proof}[Proof of Theorem~\ref{main}]
We may assume $R=1$. After translation, $u_R(y)=u(Ry)/R$ solves
\eqref{general} in $B_1$ and $Du_R(y)=Du(Ry)$. Hence
\[
 \|Du_R\|_{L^\infty(B_1)}=M,\qquad
 [Du_R]_{C^{0,\alpha}(B_{1/2})}
 =R^\alpha[Du]_{C^{0,\alpha}(B_{R/2})}.
\]
By Theorem~\ref{continuous}, $Du$ is continuous. Assume $M>0$,
since otherwise $u$ is constant in $B_1$.

Take $\rho_*$ from Lemma~\ref{oscillation-decay} and set
\[
 \mu_i=\max_j M^{p_j/p_i},\qquad
 h_0=\frac{M}{2\sqrt n},\qquad r_0=\frac{h_0}{\max_i\mu_i}.
\]
Then $\mu_i\ge M$ and $\mu_i^{p_i}=\max_j M^{p_j}$ for every $i$.
Fix $x_0\in B_{1/2}$. For $y\in Q_1$ let
\[
 x=x_0+h_0\left(\frac{y_1}{\mu_1},\ldots,\frac{y_n}{\mu_n}\right),
 \qquad v(y)=\frac{u(x)-u(x_0)}{h_0}.
\]
Since $|x-x_0|\le h_0|y|/M<1/2$, the rectangle lies in $B_1$ and
\[
 \partial_i v(y)=\frac{\partial_i u(x)}{\mu_i},\qquad
 |\partial_i v(y)|\le\frac{M}{\mu_i}\le1.
\]
For $\varphi\in C_c^\infty(Q_1)$, set $\psi(x)=\varphi(y)$ on the
rectangle and extend $\psi$ by zero. Then $\psi\in C_c^\infty(B_1)$
and $\partial_i\psi(x)=(\mu_i/h_0)\partial_i\varphi(y)$. Testing
\eqref{general} with $\psi$ and changing variables, we obtain
\[
 \begin{aligned}
 0=\sum_i\int_{B_1}G_i(\partial_i u)\,\partial_i\psi\,dx
 &=\frac{h_0^{n-1}}{\prod_j\mu_j}
 \sum_i\mu_i\int_{Q_1}G_i(\mu_i\partial_i v)\,\partial_i\varphi\,dy\\
 &=\frac{h_0^{n-1}\max_j M^{p_j}}{\prod_j\mu_j}
 \sum_i\int_{Q_1}\mu_i^{1-p_i}G_i(\mu_i\partial_i v)\,\partial_i\varphi\,dy.
 \end{aligned}
\]
Since $\int_{Q_1}\partial_i\varphi\,dy=0$, $v$ solves
\eqref{normalized} with $H_i(s)=\mu_i^{1-p_i}[G_i(\mu_i s)-G_i(0)]$.
By \eqref{power},
\[
 \Lambda^{-1}|s|^{p_i-2}\le H_i'(s)
 =\mu_i^{2-p_i}G_i'(\mu_i s)\le\Lambda |s|^{p_i-2}.
\]
Hence \eqref{mixed-bounds} holds with the same $\Lambda$.

Set $r_j=r_0\rho_*^j$. For $x\in B_{r_j}(x_0)$ we have
$|y|\le |x-x_0|/r_0<\rho_*^j$. Thus Lemma~\ref{oscillation-decay} gives
\begin{equation}\label{component-bounds}
 \osc_{B_{r_j}(x_0)}\partial_i u
 \le\mu_i\osc_{Q_{\rho_*^j}}\partial_i v
 \le 2\mu_i\,2^{-2j/p_i}
 \qquad(j\ge0).
\end{equation}
Set
\begin{equation}\label{exponent}
 \alpha_0=\frac{\log 2}{\log(1/\rho_*)},\qquad
 \alpha=\frac{2\alpha_0}{P}.
\end{equation}
Since $0<\rho_*<1/2$, we have $0<\alpha\le2\alpha_0/p_i\le\alpha_0<1$.

For $x\in B_{1/2}$ with $0<|x-x_0|<r_0$, take $j$ such that
$r_{j+1}\le |x-x_0|<r_j$. By \eqref{component-bounds} and
$\rho_*^{\alpha_0}=1/2$,
\[
 \begin{aligned}
 |\partial_i u(x)-\partial_i u(x_0)|
 \le 2\mu_i\rho_*^{2j\alpha_0/p_i}
 \le 2\mu_i\rho_*^{j\alpha}\le 2\mu_i\rho_*^{-\alpha}
       \left(\frac{|x-x_0|}{r_0}\right)^\alpha
 \le 4\mu_i\left(\frac{|x-x_0|}{r_0}\right)^\alpha .
 \end{aligned}
\]
For $|x-x_0|\ge r_0$, the same bound follows from
$|\partial_i u(x)-\partial_i u(x_0)|\le2M\le2\mu_i$.
Since $r_0$ is independent of $x_0$, it follows that
\[
 [Du]_{C^{0,\alpha}(B_{1/2})}
 \le4\sqrt n\,r_0^{-\alpha}\max_i\mu_i
 \le C\max_i\mu_i\left(\frac{\max\limits_i\mu_i}{M}\right)^\alpha .
\]
Since $\max_i\mu_i=\mu_*$, scaling back to $B_R$ gives
\eqref{anisotropic-estimate}. If all exponents are equal, then
$\mu_i=M$ for every $i$ and \eqref{equal-estimate} follows.
\end{proof}

For $G_i(t)=|t|^{p_i-2}t$, the local Lipschitz estimates in
Lemma~\ref{known} enable us to apply Theorem~\ref{main}.

\begin{proof}[Proof of Corollaries~\ref{cor-equal} and~\ref{unequal}]
Since $G_i'(t)=(p_i-1)|t|^{p_i-2}$, \eqref{power} holds with
$\Lambda=\max_i(p_i-1)$. Hence Theorem~\ref{main} gives
Corollary~\ref{unequal} and the regularity assertion in
Corollary~\ref{cor-equal}.

It remains to prove \eqref{main-estimate}. Taking $s=R/8$ in
\eqref{local-bound} for each $y\in B_{3R/4}$, we obtain
\[
 \|Du\|_{L^\infty(B_{3R/4})}
 \le C\left(\fint_{B_R}|Du|^p\,dx\right)^{1/p}.
\]
For $x,y\in B_{R/2}$, we apply \eqref{equal-estimate} on
$B_{R/4}(x)$ if $|x-y|<R/8$ and use the triangle inequality
otherwise. In both cases,
\[
 |Du(x)-Du(y)|\le C\|Du\|_{L^\infty(B_{3R/4})}
 \left(\frac{|x-y|}{R}\right)^\alpha.
\]
Combining the above two estimates, we get \eqref{main-estimate}.
\end{proof}

For the quantities $V_i(\partial_i u)$, both choices in
\eqref{scales} give the same reduction factor at every step.

\begin{rem}[H\"older estimate for $V_i(\partial_i u)$]
Let $u$ be as in Theorem~\ref{main} and fix $B_R\Subset\Omega$
with $M>0$. In the notation of the proof of Theorem~\ref{main},
for every $1\le i\le n$ we have
\[
 R^{\alpha_0}[V_i(\partial_i u)]_{C^{0,\alpha_0}(B_{R/2})}
 \le C\max_j M^{p_j/2}
       \left(\frac{\max_j\mu_j}{M}\right)^{\alpha_0},
\]
where $\alpha_0$ is given by \eqref{exponent} and $C$ depends only
on $n,\Lambda$ and the exponents.

Write $V_H(t)=\int_0^t\sqrt{H'(s)}\,ds$, so that $V_i=V_{G_i}$.
In the notation of Lemma~\ref{step}, \eqref{rescaling} and
\eqref{new-coefficients} give
\[
 \begin{aligned}
 V_{\widehat H_i}(\partial_i w(y))
 &=2m_i\int_0^{\partial_i w(y)}\sqrt{\widetilde H_i'(c_i+m_i s)}\,ds\\
 &=2\int_{c_i}^{\partial_i v(Ly)}\sqrt{H_i'(t)}\,dt
 =2\big[V_{H_i}(\partial_i v(Ly))-V_{H_i}(c_i)\big].
 \end{aligned}
\]
If $H_i$ was extended, the interval of integration lies in
$\sgn(b_i)[1/8,1]$, where $\widetilde H_i'=H_i'$.
Thus for $0<s\le1$,
\[
 \osc_{Q_{\rho_*s}} V_{H_i}(\partial_i v)
 \le\frac12\osc_{Q_s} V_{\widehat H_i}(\partial_i w).
\]
At every step $|V_{H_i}(\partial_i v)|\le\sqrt\Lambda$ by
\eqref{normalized}--\eqref{mixed-bounds}. Iterating as in
Lemma~\ref{oscillation-decay} gives
\[
 \osc_{Q_{\rho_*^j}} V_{H_i}(\partial_i v)
 \le 2\sqrt\Lambda\,2^{-j}\qquad(j\ge0).
\]
For $R=1$, the initial change of variables gives
\[
 V_{H_i}(\partial_i v(y))
 =\mu_i^{1-p_i/2}\int_0^{\partial_i v(y)}\sqrt{G_i'(\mu_i s)}\,ds
 =\mu_i^{-p_i/2}V_i(\partial_i u(x)).
\]
Returning to the original coordinates as in \eqref{component-bounds},
we obtain
\[
 \osc_{B_{r_j}(x_0)}V_i(\partial_i u)
 \le 2\sqrt\Lambda\,\mu_i^{p_i/2}2^{-j}
 =2\sqrt\Lambda\,2^{-j}\max_k M^{p_k/2}.
\]
For $r_{j+1}\le |x-x_0|<r_j$, use
$2^{-j}=(r_j/r_0)^{\alpha_0}\le2(|x-x_0|/r_0)^{\alpha_0}$.
For $|x-x_0|\ge r_0$, use
$|V_i(\partial_i u)|\le\sqrt\Lambda\,M^{p_i/2}$.
Scaling back gives the stated estimate.
\end{rem}

We conclude with two examples concerning Corollaries~\ref{cor-equal}
and~\ref{unequal}.

\begin{rem}[An upper bound for the exponent]
The exponent in Corollary~\ref{cor-equal} cannot exceed $1/(p-1)$
even if $|Du|$ is bounded away from zero (see~\cite[Remark~1.1]{BB}).
In fact, set $q=p/(p-1)$ and
\[
 u(x)=\frac{|x_1|^q-|x_2|^q}{q},\qquad x\in\R^n.
\]
Since $(q-1)(p-1)=1$, we have
\[
 \big(|\partial_i u|^{p-2}\partial_i u\big)_{i=1}^n
 =(x_1,-x_2,0,\ldots,0).
\]
Thus $u$ is a weak solution of \eqref{problem}. Taking
$x_0=\mathbf e_2$, we obtain
\[
 |Du|\ge|\partial_2u|\ge 2^{-1/(p-1)}\quad\text{in }B_{1/2}(x_0),
 \qquad
 |Du(x_0+t\mathbf e_1)-Du(x_0)|=|t|^{1/(p-1)}.
\]
\end{rem}

\begin{samepage}
\begin{rem}[Local boundedness for unequal exponents]
The local boundedness assumption in Corollary~\ref{unequal} cannot
be omitted in general. Following Giaquinta~\cite{Giaquinta}, let
$x=(x',t)\in\R^5\times\R$, $r=|x'|$ and
\[
 u(x',t)=\frac{t^2}{\sqrt{12}\,r}\quad\text{for }r>0,\qquad u(0,t)=0.
\]
For $r>0$, by direct calculation,
\begin{align*}
 D_{x'}u&=-\frac{t^2x'}{\sqrt{12}\,r^3},&
 \partial_t u&=\frac{2t}{\sqrt{12}\,r},\\
 \Delta_{x'}u&=-\frac{2t^2}{\sqrt{12}\,r^3},&
 \partial_t\big((\partial_tu)^3\big)&=\frac{2t^2}{\sqrt{12}\,r^3}.
\end{align*}
Since $|D_{x'}u|^2+|\partial_tu|^4=7t^4/(36r^4)$ and
$dx'=r^4\,dr\,d\sigma$, both $u$ and the energy density are locally integrable.
For $\varphi\in C_c^\infty(\R^6)$, integrating by parts on $\{r>s\}$,
we bound the boundary terms for the first derivatives by
$C_\varphi s^4s^{-1}=C_\varphi s^3$. Similarly, since the outer
unit normal on $\{r=s\}$ is $(-x'/s,0)$, we have
\[
 \left|\int_{\{r>s\}}\big(D_{x'}u\cdot D_{x'}\varphi
       +(\partial_tu)^3\partial_t\varphi\big)\,dx\right|
 \le C_\varphi s^4s^{-2}=C_\varphi s^2.
\]
Letting $s\rightarrow0$, we see that $u$ is a weak solution of
the equation in Corollary~\ref{unequal} with exponents
$(2,2,2,2,2,4)$. However, $u$ is unbounded in any neighborhood
of $(0,1)$.
\end{rem}

\end{samepage}

\section*{Acknowledgment of AI assistance}
Our choice of the auxiliary function $F$ in \eqref{height}
was motivated in part by the geometric argument of Colombo
and Figalli~\cite{CF}. GPT-6.2 Astra (OpenAI) suggested the
specific form of $F(z)=|z|^2+\sum_{i=1}^n|z_i|$ to control the gradient components
in the degenerate directions and helped us find the counterexample
in Section~\ref{sec:continuity}. We also used AI to search
the literature, identify the two counterexamples in
Section~\ref{sec:holder} (see~\cite[Remark~1.1]{BB} and
\cite{Giaquinta}), and polish the English of the manuscript.

\renewcommand{\bibliofont}{\small}

\end{document}